\documentclass[10pt,reqno]{amsart}
\usepackage[T1]{fontenc}
\usepackage[
    top=3cm,
    bottom=3cm,
    left=3cm,
    right=3cm
]{geometry}
\usepackage{amssymb}
\usepackage{mathtools}
\mathtoolsset{showonlyrefs}
\usepackage{hyperref}   
\usepackage{enumitem}
\newtheorem{theorem}{Theorem}[section]
\newtheorem{lemma}[theorem]{Lemma}

\newtheorem{proposition}[theorem]{Proposition}

\theoremstyle{definition}
\newtheorem{definition}[theorem]{Definition}

\theoremstyle{remark}
\newtheorem{remark}[theorem]{Remark}

\numberwithin{equation}{section}

\newcommand{\norm}[1]{\left\lVert #1 \right\rVert}
\newcommand{\pr}[1]{\left( #1 \right)}
\newcommand{\braces}[1]{\left\{ #1 \right\}}
\newcommand{\abs}[1]{\left | #1 \right|}
\newcommand{\inner}[1]{\langle{#1}\rangle}

\newcommand{\tnorm}[1]{{|\!|\!| #1 |\!|\!|}}
\title[Recovery and Stability for NLS]{Recovery and stability of
singular spatially-dependent coefficients in the NLS equation}

\author{Luccas Campos}
\address{Department of Mathematics, Universidade Federal de Minas Gerais, Brazil}
\email{luccas@mat.ufmg.br}

\author{Jayden B. Gonzalez}
\address{Department of Mathematics, Universidade Federal de Minas Gerais, Brazil}
\email{jhayden@ufmg.br}

\begin{document}
\begin{abstract}
    Building on the work of Strauss, Weder, Watanabe, and Murphy on inverse scattering, we consider {nonlinear Schrödinger equations (NLS)} with a spatially dependent coefficient
\begin{equation*}
    (i\partial_{t}+\Delta)u=V(x)|u|^{\alpha-1}u,
\end{equation*}
in dimensions $d \geq 3$, where $V$ belongs to suitable Lorentz spaces. We prove small-data scattering and show that the scattering map completely determines $V$ in the regime $1+2/d<\alpha\leq 1+4/(d-2)$. Moreover, if additionally $\alpha\geq 1 + 4/d$, we prove a stability result.
\end{abstract}

\maketitle

\section{Introduction}

Inverse problems for nonlinear dispersive equations typically attempt to understand to what extent
information about the evolution of a solution determines the underlying
equation. For the nonlinear Schrödinger equation (NLS), a natural question
is whether the scattering operator determines the spatially dependent
nonlinear coefficient. We consider
\begin{equation}\label{eq:NLS}
    (i\partial_t+\Delta)u
    = V(x)|u|^{\alpha-1} u,
    \qquad (t,x)\in\mathbb{R}\times\mathbb{R}^d,
 \end{equation}
and study the recovery of \(V\) from scattering data. 
Recovery of the nonlinear information from such data has a decades-long
history. 
An early contribution to nonlinear inverse scattering is the work of
Morawetz and Strauss \cite{MorawetzStrauss1973}, who studied the inverse
scattering problem for the nonlinear Klein-Gordon equation. For the
nonlinear Schrödinger equation with a spatially dependent nonlinear
coefficient, Strauss \cite{Strauss1974} established small-data scattering
and showed that suitable information encoded in the scattering map
can be used to recover the nonlinear evolution.

This work established a foundational principle:
although the coefficients and powers enter the evolution through a nonlinear
equation, suitable asymptotic measurements can reveal their structure.

Weder {\cite{Weder1997,Weder2000,Weder2001MMAS,Weder2001}} subsequently developed inverse-scattering results for nonlinear
Schrödinger equations involving potentials and nonlinear coupling
coefficients, in dimensions $d=1$ and $d\geq 3$. This work broadened the range of
equations and unknowns accessible to inverse-scattering methods. Related
reconstruction results for Hartree-type nonlinearities were obtained by
Watanabe {\cite{Watanabe2001,Watanabe2002}} {(see also Sasaki \cite{Sasaki2007,Sasaki2008,Sasaki2012} and Sasaki and Watanabe \cite{SasakiWatanabe2005})}, who later \cite{Watanabe2018} developed a time-dependent
approach to inverse problems for nonlinear Schrödinger equations,
using highly oscillatory initial data to relate scattering information
to integral transforms of the unknown coefficient. These results illustrate a useful connection
between nonlinear inverse scattering and classical inverse problems
based on ray transforms. The role of the scattering map
in encoding nonlinear interactions is also related to the analyticity
theory developed by Carles and Gallagher \cite{CarlesGallagher2009} {and by Pausader and Strauss \cite{PausaderStrauss2009}} for scattering operators of
semilinear dispersive equations.

A complementary direction is the recovery of the nonlinearity itself,
rather than a single spatial coefficient. Killip, Murphy, and Vi\c{s}an \cite{KillipMurphyVisan2023}
proved that, under suitable assumptions, the scattering map uniquely
determines the nonlinearity for a class of two-dimensional nonlinear
Schrödinger equations. Their approach
exploits the structure of the scattering map and reduces the inverse
problem to an appropriate convolution equation. Subsequent work \cite{KillipMurphyVisan2025} treats
more general gauge-invariant Schrödinger nonlinearities and establishes
uniqueness from small-data scattering information (see also \cite{HuKillipVisan2025,SaBarretoUhlmannWang2022} for wave equations).

More recent work has dealt with coefficient recovery with an emphasis on
weaker regularity assumptions and a broader range of nonlinearities.
Murphy \cite{Murphy2023} studied the recovery of a spatially dependent coefficient
directly from the NLS scattering map, building on the approaches of
Strauss, Weder, and Watanabe. By using Strichartz estimates instead of relying directly on dispersive
estimates, Murphy lowered the regularity assumptions required in
earlier coefficient-recovery results and extended them to the full
mass-subcritical regime. He also extended Watanabe's approach to the
mass-critical and mass-subcritical regimes in dimensions $d\geq 3$,
using a small-data formulation that removes the need for sign conditions on the coefficient. In a related but distinct setting, Hogan, Murphy, and Grow
\cite{HoganMurphyGrow2023} studied the recovery of a spatially localized
cubic nonlinearity from solution measurements. By using small-amplitude
wave packets, they showed that the nonlinear phase acquired by the
solution determines the X-ray transform of the coefficient.

Quantitative recovery has also received increasing attention. Chen and
Murphy \cite{ChenMurphy2024} established stability estimates for recovering a spatially
dependent coefficient from NLS scattering data in three dimensions {(see also \cite{ChenMurphy2024IMRN,ChenMurphy2025} for modified scattering and further stability results)}. Their results go beyond injectivity by controlling
differences between coefficients in terms of the differences between the
corresponding scattering data.

Recently, Killip, Murphy, Vi\c{s}an, and the first author \cite{CamposKillipMurphyVisan2026} revisited
the determination of radial nonlocal nonlinearities from the scattering
map. 

Together with the results discussed above, this development highlights the growing role of inverse-scattering methods in recovering both local coefficients and more general nonlinear structures from asymptotic data.

The present work contributes to this line of research by proving
injectivity and stability for the recovery of the spatially dependent
coefficient in \eqref{eq:NLS}. More precisely, we assume mild hypotheses on $V$ in order to have the usual scattering theory in $H^1(\mathbb R^d)$.
Earlier inverse-scattering results typically imposed substantially
stronger regularity assumptions on the spatially dependent coefficients. Other assumptions usually involved decay and repulsivity conditions. In contrast, we show that
Lorentz-type bounds on $V$ and $\nabla V$ suffice
for the recovery results established here.

We start by defining our \textit{admissible} potentials. 

\begin{definition}\label{Def:admissible}
    Let $d\geq 3$ and $1+2/d<\alpha\leq 1+4/(d-2)$. Throughout the whole manuscript, we fix $b_d>2d/(d+2)$ arbitrarily close to $2d/(d+2)$. For $M>0$, a function $V: \mathbb{R}^{d}\to \mathbb{C}$ is called $M$-\emph{admissible} if there exist $1 < a, b \leq \infty$ such that $V\in L^{a,\infty}(\mathbb{R}^{d})$ and $\nabla V \in L^{b,\infty}(\mathbb{R}^{d})$ (see Definition~\ref{Def:lorentz_space}), and
\begin{align}
    a>d,& \quad \frac{2d}{4-(d-2)(\alpha-1)}
\leq a\leq p_\alpha,\\
    b\geq b_d,& \quad \frac{2d}{6-(d-2)(\alpha-1)}
\leq b\leq p_\alpha,
\end{align}
with
\[
p_\alpha=
\begin{cases}
\dfrac{2d}{4-d(\alpha-1)},
& 1<\alpha<1+\dfrac{4}{d},\\[2mm]
\infty,
& 1+\dfrac{4}{d}\leq\alpha
  \leq1+\dfrac{4}{d-2}.
\end{cases}
\]
Moreover, we require $V$ to satisfy
\begin{equation}
    \|V\|_{L^{a,\infty}}+ \|\nabla V\|_{L^{b,\infty}} \leq M.
\end{equation}
    
\end{definition}

\begin{remark}
The above definition allows for considering either bounded or singular functions.
For example, it admits potentials of the form
\begin{equation}
    V(x)=(1+|x|)^{-\nu}, \qquad V(x)= |x|^{-\nu}, \qquad  \text{or}\qquad V(x)=\sum_{k=0}^{\infty}2^{-k}|x-x_{k}|^{-\nu},
\end{equation}
where $(x_{k})$ is any sequence in $\mathbb{R}^{d}$, and 

\begin{equation}
    \max\Big\{0,\,2-\tfrac{d(\alpha-1)}{2}\Big\}\le\nu\le 2-\tfrac{(d-2)(\alpha-1)}{2},\qquad \nu<1.
\end{equation}
For $d=3$ and $\alpha \geq 7/3$, our definition of admissibility includes the bounded case $V \in W^{1,\infty}(\mathbb R^3)$ of {\cite{ChenMurphy2024}}.
\end{remark}

\begin{remark}
    The inclusion $L^{r,p}(\mathbb R^{d}) \subset L^{r,\infty}(\mathbb R^{d}) $ for all $1\leq r< \infty$, $1\leq p \leq \infty$ implies that spaces of intermediate second indices are covered by the definition of admissibility.
\end{remark}
\begin{remark}
    The hypotheses on $a$ and $b$, especially $b \geq b_d > 2d/(d+2)$, are imposed so the implicit constants in the estimates remain finite and uniform for all admissible choices of $a$ and $b$.
\end{remark}

Lorentz spaces {\cite{Grafakos,HuntLpq,Richard}}
provide a finer scale of integrability than the usual Lebesgue spaces 
and are well suited to local and global well-posedness estimates. In fact, our first result states that sufficiently small data in $H^1(\mathbb R^d)$ scatter.

\begin{theorem}[Small-data scattering]\label{TS}
    Let $d\geq 3$, $1+2/d<\alpha\leq 1+4/(d-2)$, and $M>0$. Then, there exists $\varepsilon_{sd}(M, \alpha, d)>0$ such that, for any $M$-admissible $V$ in the sense of Definition \ref{Def:admissible}, and for any $u_{-}\in H^{1}(\mathbb{R}^{d})$ such that $\norm{u_{-}}_{H^{1}}<\varepsilon_{sd}$, there exists a unique global solution 
        \begin{equation}
            u\in C(\mathbb{R}:H^{1}(\mathbb{R}^{d}))\cap L^{2\alpha}(\mathbb{R}:H^{1,\frac{2d\alpha}{d\alpha-2},2\alpha}(\mathbb{R}^{d})),
        \end{equation}
    to \eqref{eq:NLS} and $u_{+}\in H^{1}(\mathbb{R}^{d})$ such that
\begin{equation}\label{scatter1}
            \lim_{t\to\pm\infty}\norm{u(t)-e^{it\Delta}u_{\pm}}_{H^{1}_x}=0.
        \end{equation}
\end{theorem}

Therefore, the usual scattering map $u_- \mapsto {u_+}$ is well-defined.

\begin{definition}
 Let $d\geq 3$, $1+2/d<\alpha\leq 1+4/(d-2)$, $M>0$ and let $V$ be an $M$-admissible function in the sense of Definition \ref{Def:admissible}. Let $B_M = B(0,\varepsilon_{sd}(M,\alpha,d))\subset H^{1}(\mathbb R^d)$ be a sufficiently small ball around the origin with radius given in Theorem \ref{TS}. We define the scattering map as
    \begin{gather}
    \mathcal{S}_{V}: B_M\to H^{1}(\mathbb{R}^d), \\
    \mathcal{S}_{V}(u_{-})=u_{+},
\end{gather}
    where $u_{+}$ is given by Theorem \ref{TS}.
    \end{definition}

For a wide range of $\alpha$, we can prove that $V \mapsto \mathcal S_{V}$ is one-to-one.

\begin{theorem}[Injectivity]\label{uniqueness}
     Let $d\geq 3$, $1+2/d<\alpha\leq 1+4/(d-2)$, $M>0$ and let $V_{1}$ and $V_{2}$ be $M$-admissible functions in the sense of Definition \ref{Def:admissible}. Let also $$ \mathcal{S}_{V_{j}}: B_M \to H^{1}(\mathbb R^d), \quad j=1,\,2,$$ be the scattering maps associated with {\eqref{eq:NLS}}. If $\mathcal{S}_{V_1}=\mathcal{S}_{V_2}$ on $B_M$, then $V_{1}=V_{2}$ almost everywhere.
\end{theorem}

\begin{remark}\label{Remarkborn}
    The condition on $\alpha$ comes from the Born approximation for small data
\begin{equation}
    u_+ = u_{-}  -i\int_{-\infty}^{+\infty}e^{-is\Delta}\pr{V|e^{is\Delta}u_{-}|^{\alpha-1}e^{is\Delta}u_{-}}ds + O(\|u_-\|_{H^1}^{2\alpha-1})
\end{equation}
and from an approximate identity argument, by taking $u_-$ in the form of a localized Gaussian
$$
u_- = \,e^{-\frac{|x-x_{0}|^{2}}{4\sigma^{2}}}.
$$
As $\sigma \to 0^+$, we are led to the asymptotics of the relative scattering shift $i\langle u_+-u_-,u_-\rangle_{L^2}$:
$$\int\int_{\mathbb{R}\times \mathbb{R}^{d}}|e^{it\Delta}u_-|^{\alpha+1}Vdx\,dt \sim V(x_0) \,\sigma^{d+2}  \int\int_{\mathbb{R}\times \mathbb{R}^{d}}      (1+t^{2})^{-\frac{d(\alpha+1)}{4}}e^{-\frac{|x|^{2}(\alpha+1)}{4(1+t^{2})}}{\,dx\,dt},
$$
and the integral on the right-hand side converges if, and only if, we are in the short-range regime $\alpha>1+2/d$.
\end{remark} 

\begin{remark}
    We note that our choice of initial conditions is small in $H^1(\mathbb R^d)$ as $\sigma \to 0^+$ only if $d\geq 3$.
    Even though this can be ameliorated by considering rescaled Gaussians, most of the spaces involved in estimating the Born approximation in lower dimensions have to be adapted to use less than one full derivative. To keep the presentation lean, while keeping our {hypotheses} minimal,  we chose not to address the lower dimensions $d = 1,2$ here.
\end{remark}
Now, considering the case $1+4/d \leq \alpha \leq 1+4/(d-2)$, we are able to define a suitable (extended) distance $\tnorm {{\mathcal{S}_{V_1}-\mathcal{S}_{V_2}}}_M$ between scattering maps (see Definition~\ref{nsm}) and prove stability.

\begin{theorem}[Stability]\label{stability}
    Let $d\geq 3$,  $1+\frac{4}{d}\leq \alpha\leq 1+\frac{4}{d-2}$, $M>0$ and let $V_{1}$ and $V_{2}$ be $M$-admissible functions in the sense of Definition \ref{Def:admissible}. Let $\mathcal{S}_{V_{j}}: B_{M}\to H^{1}(\mathbb R^d)$, $j=1,2$ be the corresponding scattering maps. Then 
    \begin{equation}
        |(V_{1}-V_{2})(x)|\lesssim_{d,\alpha} \tnorm{\mathcal{S}_{V_{1}}-\mathcal{S}_{V_2}}_M,
   \end{equation}
   for almost every $x\in \mathbb{R}^{d}$.
\end{theorem}

\begin{remark}
    Note that this range of $\alpha$ lies
between the mass-critical and the energy-critical regimes in the classical case $V \equiv 1$. 
We also note that $V_1$ and $V_2$ potentially belong to different spaces, which leads us to estimate the difference $V_1-V_2$ almost everywhere instead of in any other particular weak-$L^p$ space. Our results thus provide quantitative control of the difference
between two coefficients from the difference between their scattering
data, complementing earlier uniqueness and stability results for
nonlinear inverse-scattering problems.
\end{remark}

\section{Preliminaries}\label{sec:preliminaries}
In this section, we recall the definition of  Lorentz spaces and some useful inequalities. We also present the Strichartz estimates in these spaces.

\begin{definition}[Lorentz space, {\cite[Section~1.4]{Grafakos}}]\label{Def:lorentz_space}
If $f : \mathbb{R}^d \to \mathbb{C}$ is a measurable function, let \mbox{$f^{\ast} : [0,\infty) \to [0,\infty]$} denote its decreasing rearrangement, defined by
\begin{equation}
    f^{\ast}(t) := \inf \braces{ \lambda > 0 : d_f(\lambda) \le t },
\end{equation}
where $d_f(\lambda) = \mu(\braces{x \in \mathbb{R}^d : |f(x)| > \lambda\})}$. For $1 \le r < \infty$ and $1 \le p \le \infty$, the Lorentz space $L^{r,p}(\mathbb{R}^d)$ consists of all measurable functions $f : \mathbb{R}^d \to \mathbb{C}$ for which the quasinorm
\begin{equation}
    \norm{f}_{L^{r,p}(\mathbb{R}^d)}^{\ast} := 
    \begin{cases}
        \displaystyle \pr{\int_0^\infty \pr{t^{\frac{1}{r}} f^{\ast}(t)}^p \frac{dt}{t}}^{\frac{1}{p}}, & \text{if } 1 \le p < \infty, \\[1em]
        \displaystyle \sup_{t > 0} t^{\frac{1}{r}} f^{\ast}(t), & \text{if } p = \infty,
    \end{cases}
\end{equation}
is finite. Moreover, we set $L^{\infty,\infty}(\mathbb{R}^d) := L^{\infty}(\mathbb{R}^d)$ with $\norm{\cdot}_{L^{\infty,\infty}} := \norm{\cdot}_{L^{\infty}}$ so that, in particular, $L^{r,r}(\mathbb{R}^d) = L^r(\mathbb{R}^d)$ for all $1 \le r \le \infty$, and we note that on $L^{1,1}(\mathbb{R}^d) = L^1(\mathbb{R}^d)$, the functional $\norm{\cdot}_{L^{1,1}(\mathbb{R}^d)} := \norm{\cdot}_{L^{1,1}(\mathbb{R}^d)}^{\ast} = \norm{\cdot}_{L^1(\mathbb{R}^d)}$ is already a genuine norm.

For $1 < r < \infty$ and $1 \le p \le \infty$, letting $f^{\ast\ast}(t) := \frac{1}{t}\int_0^t f^{\ast}(s)\,ds$ denote the maximal function of $f^{\ast}$, we define the norm
\begin{equation}
    \norm{f}_{L^{r,p}(\mathbb{R}^d)} := 
    \begin{cases}
        \displaystyle \pr{\int_0^\infty \pr{t^{\frac{1}{r}} f^{\ast\ast}(t)}^p \frac{dt}{t}}^{\frac{1}{p}}, & \text{if } 1 \le p < \infty, \\[1em]
        \displaystyle \sup_{t > 0} t^{\frac{1}{r}} f^{\ast\ast}(t), & \text{if } p = \infty.
    \end{cases}
\end{equation}
Equipped with $\norm{\cdot}_{L^{r,p}(\mathbb{R}^d)}$, the spaces $L^{r,p}(\mathbb{R}^d)$ ($1 < r < \infty$, $1 \le p \le \infty$), $L^{1,1}(\mathbb{R}^d)$, and $L^{\infty,\infty}(\mathbb{R}^d)$ are all Banach spaces. Furthermore, for $1 < r < \infty$ and $1 \le p \le \infty$, this norm is equivalent to the quasinorm $\norm{\cdot}_{L^{r,p}(\mathbb{R}^d)}^{\ast}$, since
\begin{equation}\label{eq:norm_equiv}
    \norm{f}_{L^{r,p}(\mathbb{R}^d)}^{\ast} \le \norm{f}_{L^{r,p}(\mathbb{R}^d)} \le \frac{r}{r-1}\norm{f}_{L^{r,p}(\mathbb{R}^d)}^{\ast}.
\end{equation}
\end{definition}

Throughout this work, we use the following inequalities:

\begin{lemma}[{\cite[Proposition~1.4.10]{Grafakos}}]\label{InclusionGraf}
    Let $1 \leq r < \infty$ and $1 \leq p_{1} \leq p \leq \infty$. Then $L^{r,p_1}\subset L^{r,p}$, with
    \begin{equation}
        \norm{f}_{L^{r,p}}^{\ast} \lesssim_{r,p,p_{1}} \norm{f}_{L^{r,p_{1}}}^{\ast}.
    \end{equation}
\end{lemma}

\begin{lemma}[Hölder's inequality {\cite[Theorem~4.5]{HuntLpq}}]\label{Holder Inequality}
    Let $1 \leq r,\,r_{1},\,r_{2} < \infty$ and $1 \leq p, p_{1}, p_{2} \leq \infty$ be such that 
    \begin{equation*}
        \frac{1}{r}=\frac{1}{r_{1}}+\frac{1}{r_{2}}, \quad \frac{1}{p}\leq\frac{1}{p_{1}}+\frac{1}{p_{2}}.
    \end{equation*}
    Then,
    \begin{equation}\label{Lemma:Holder}
        \norm{fg}_{L^{r,p}}^{\ast} \lesssim \norm{f}_{L^{r_{1},p_{1}}}^{\ast} \norm{g}_{L^{r_{2},p_{2}}}^{\ast}.
    \end{equation}
    The implicit constant depends on $r,p,r_1,p_1,r_2,p_2$, and is uniformly bounded if $r,r_1,r_2$ are allowed to vary on a compact set.
    
    Moreover, if $1 \leq r, r_{2} < \infty$, $1 \leq r_{1} \leq \infty$, and $1 \leq p, p_{2} \leq \infty$ are such that
    \begin{equation*}
        \frac{1}{r}=\frac{1}{r_{1}}+\frac{1}{r_{2}}, \quad \frac{1}{p}\leq\frac{1}{p_{2}},
    \end{equation*}
    we have
    \begin{equation}\label{Lemma:Holder_2}
        \norm{fg}_{L^{r,p}}^{\ast} \lesssim_{p,r_{2},p_2} \norm{f}_{L^{r_{1},\infty}}^{\ast} \norm{g}_{L^{r_{2},p_{2}}}^{\ast},
    \end{equation}
    where the implicit constant is uniformly bounded if $r$ and $r_2$ are allowed to vary on a compact set, even if $r_1$ varies unboundedly.
\end{lemma}
\begin{proof}
    The first claim follows from \cite[Theorem~4.5]{HuntLpq}. For the second claim, if $r_1 = \infty$, then $r = r_2$ and \eqref{Lemma:Holder_2} follows directly from $\norm{fg}_{L^{r_2,p}}^{\ast} \leq \norm{f}_{L^{\infty}} \norm{g}_{L^{r_2,p}}^{\ast}$ and Lemma~\ref{InclusionGraf}. Suppose now that $1 \leq r_1 < \infty$. For $t > 0$, we have  
    \begin{equation}
        t^{\frac{1}{r}}(fg)^{\ast}(t) \leq t^{\frac{1}{r}}f^{\ast}\pr{\frac{t}{2}}g^{\ast}\pr{\frac{t}{2}} \leq 2^{\frac{1}{r}}\norm{f}_{L^{r_{1},\infty}}^{\ast}\pr{\frac{t}{2}}^{\frac{1}{r_{2}}}g^{\ast}\pr{\frac{t}{2}}.
    \end{equation}
    Since $2^{\frac{1}{r}}\leq 2$ and $p_{2}\leq p$, Definition~\ref{Def:lorentz_space} and Lemma~\ref{InclusionGraf} yield
    \begin{equation}
        \norm{fg}_{L^{r,p}}^{\ast} \leq 2 \norm{f}_{L^{r_{1},\infty}}^{\ast}\norm{g}_{L^{r_{2},p}}^{\ast} \lesssim_{p,r_{2},p_2}\norm{f}_{L^{r_{1},\infty}}^{\ast}\norm{g}_{L^{r_{2},p_{2}}}^{\ast}. 
    \end{equation}
\end{proof}

\begin{remark}\label{rem:holder_norm}
    By the equivalence \eqref{eq:norm_equiv} (and the identities $\norm{\cdot}_{L^{1,1}} = \norm{\cdot}_{L^{1,1}}^{\ast}$ and $\norm{\cdot}_{L^{\infty,\infty}} = \norm{\cdot}_{L^{\infty,\infty}}^{\ast}$), the estimates in Lemma~\ref{InclusionGraf} and Lemma~\ref{Holder Inequality} remain valid when $\norm{\cdot}^{\ast}$ is replaced by the norm $\norm{\cdot}$, provided all first indices lie in $(1,\infty)$ or correspond to the endpoints $(1,1)$ or $(\infty,\infty)$. Moreover, the uniformity properties of the implicit constants in Lemma~\ref{Holder Inequality} continue to hold provided the left-hand side index $r$ either equals $1$ (with $p=1$) or stays bounded away from $1$, since $\frac{r}{r-1}$ is uniformly bounded in this case.
\end{remark}

\begin{definition}
    Let $s\in \mathbb{R}$, $1<r<\infty$, and $1\leq p \leq \infty$. We write 
    \begin{equation}
        \norm{u}_{H^{s,r,p}(\mathbb{R}^{d})}=\norm{\inner{\nabla}^{s}u}_{L^{r,p}} \quad \text{and} \quad  \norm{u}_{\dot{H}^{s,r,p}(\mathbb{R}^{d})}=\norm{(-\Delta)^{s/2}u}_{L^{r,p}(\mathbb{R}^{d})},
    \end{equation}
    where $\inner{\nabla}=(1-\Delta)^{1/2}$.
\end{definition}

\begin{lemma}[Sobolev embedding {{\cite[Lemma~2.5]{Kowa}}}]
    Fix $1<r_{2}\leq r_{1}<\infty$, $s\geq 0$ and $1 \leq p\leq \infty$ such that 
    \begin{equation}
        \frac{1}{r_{1}}+\frac{s}{d}=\frac{1}{r_{2}}.
    \end{equation}
    Then
    \begin{equation}
        \norm{f}_{L^{r_{1},p}}\lesssim_{r_1,r_2,p,s,d} \norm{f}_{\dot{H}^{s,r_{2},p}}.
    \end{equation}
\end{lemma}

\begin{proposition}[Strichartz estimates]\label{newstrichartz}

Let $d\geq 3$ and let $(q,r)$ be a Strichartz-admissible pair, that is, $2\leq q\leq \infty$ and $2\leq r\leq 2d/(d-2)$ such that
\[
\frac{2}{q}=d\pr{\frac{1}{2}-\frac{1}{r}}.
\]
Let $(\tilde{q},\tilde{r})$ be another Strichartz-admissible pair. Then:

    \begin{enumerate}[label=(\roman*)]
        \item
            \begin{equation*}
                \norm{e^{it\Delta}f}_{L^{q}_{t}L_{x}^{r,2}(\mathbb{R}\times\mathbb{R}^{d})}\lesssim_d \norm{f}_{L^{2}(\mathbb{R}^{d})},
            \end{equation*}
        \item
            \begin{equation*}
            \norm{\int_{-\infty}^{t}e^{i(t-s)\Delta}F(s)\,ds}_{L^{q}_{t}L_{x}^{r,2}(\mathbb{R}\times \mathbb{R}^{d})}\lesssim_d \norm{F}_{L^{\tilde{q}'}_{t}L^{\tilde{r}',2}_{x}(\mathbb{R}\times \mathbb{R}^{d})},
        \end{equation*}
        \item 
        \begin{equation*}
            \norm{\int_{\mathbb{R}} e^{-it\Delta}g(x,t)\,dt}_{L^{2}_{x}(\mathbb{R}^{d})}\lesssim_d \norm{g}_{L^{\tilde{q}'}_{t}L^{\tilde{r}',2}_{x}(\mathbb{R}\times \mathbb{R}^{d})}.
        \end{equation*}
    \end{enumerate}
\end{proposition}
The estimates $(i)$ and $(ii)$ above follow from \cite[Proposition~2.1]{LXuan} (see also \cite[Proposition~2.8]{Kowa}), while the estimate in $(iii)$ follows directly from $(i)$ by duality. Note that the constants are independent of the choices of Strichartz-admissible pairs.

\section{Proofs of the Main Results}\label{sec:main-results}
\begin{proof}[Proof of Theorem \ref{TS}]
Set
      \begin{equation}
              X=L^{\infty}_{t}H^{1}_{x}\cap L^{2\alpha}_{t}H^{1,\frac{2d\alpha}{d\alpha-2},2\alpha}_{x}.
      \end{equation}
We define the space $(E,\rho)$ by 

\begin{equation}\label{HI}
    E=\braces{ u\in X \middle|
    \begin{aligned}
        \norm{u}_{L^{2\alpha}_{t} L^{\frac{2d\alpha}{d\alpha-2},2\alpha}_{x}(\mathbb{R}\times \mathbb{R}^{d})}\leq 2C\norm{u_{-}}_{L^{2}},\\
        \norm{u}_{L^{\infty}_{t}H^{1}_{x}(\mathbb{R}\times \mathbb{R}^{d})}+\norm{u}_{L^{2\alpha}_{t}H_{x}^{1,\frac{2d\alpha}{d\alpha-2},2\alpha}(\mathbb{R}\times \mathbb{R}^{d})}\leq 2C\norm{u_{-}}_{H^{1}}
    \end{aligned}},
\end{equation}
where $C(\alpha,d)>0$ arises from the Strichartz estimates and the Sobolev embedding, and $\rho$ is given by
\begin{equation*}
	\rho(u,v):=\norm{u-v}_{L^{\infty}_{t}L^{2}_{x}}+\norm{u-v}_{L^{2\alpha}_{t}L^{\frac{2d\alpha}{d\alpha-2},2\alpha}_{x}}.
\end{equation*}
We then claim that $E$ is a complete metric space. Let  $(u_n)\subset E$ be a Cauchy sequence. By the completeness of the spaces defining $\rho$, there exists $u$ such that $u_{n}\to u$ in $L^{\infty}_{t}L^{2}_{x}\cap L^{2\alpha}_{t}L^{\frac{2d\alpha}{d\alpha-2},2\alpha}_{x}$. By reflexivity, after passing to a subsequence, we have $u_{n}\rightharpoonup v$ weakly in $L^{2\alpha}_{t}H^{1,\frac{2d\alpha}{d\alpha-2},2\alpha}_{x}$. Moreover, since $(u_{n})$ is bounded in $L_{t}^{\infty}H^{1}_{x}$, by Banach-Alaoglu, after passing to a subsequence, we have $u_{n}\overset{\ast}{\rightharpoonup} w$ weakly-$\ast$ in $L_{t}^{\infty}H^{1}_{x}$. By uniqueness of distributional limits, $u=v=w$. Thus,
        \begin{equation}
            \norm{u}_{L^{\infty}_{t}H^{1}_{x}}+\norm{u}_{L^{2\alpha}_{t}H^{1,\frac{2d\alpha}{d\alpha-2},2\alpha}_{x}}\leq \liminf_{n\to \infty} \left(\norm{u_{n}}_{L^{\infty}_{t}H^{1}_{x}}+\norm{u_{n}}_{L^{2\alpha}_{t}H^{1,\frac{2d\alpha}{d\alpha-2},2\alpha}_{x}}\right)\leq 2 C\norm{u_{-}}_{H^{1}}.
        \end{equation}
Furthermore,
\begin{equation}
    \norm{u}_{L^{2\alpha}_{t}L^{\frac{2d\alpha}{d\alpha-2},2\alpha}_{x}}=\lim_{n\to \infty}\norm{u_{n}}_{L^{2\alpha}_{t}L^{\frac{2d\alpha}{d\alpha-2},2\alpha}_{x}}\leq 2C\norm{u_{-}}_{L^{2}}.
\end{equation}
        Hence $u\in E$.

Consider the Duhamel operator associated with \eqref{eq:NLS}, 
    \begin{equation}\label{Duhamel}
        \Phi(u)(t):=e^{it\Delta}u_{-}-i\int_{-\infty}^{t}e^{i(t-s)\Delta}V(x)|u|^{\alpha-1}u(s)ds.
    \end{equation}
Define $\gamma_{a}$ and $\gamma_{b}$ by 
    \begin{equation}\label{gammas}
        \frac{1}{\gamma_{a}}:=\frac{1}{\alpha-1}\pr{\frac{\alpha+1}{d\alpha}-\frac{1}{a}},\qquad \frac{1}{\gamma_{b}}:=\frac{1}{\alpha}\pr{\frac{d+2}{2d}-\frac{1}{b}}.
    \end{equation}
The admissibility conditions in Definition \ref{Def:admissible} ensure that $1<\gamma_{a},\gamma_{b}< \infty$, and 
\begin{equation}\label{eq:range_gamma_a}
       0<\max\Big\{\frac{1}{d\alpha(\alpha-1)},\ \frac{d\alpha-2}{2d\alpha}-\frac1d\Big\}\leq \frac{1}{\gamma_{a}} \leq \frac{d\alpha-2}{2d\alpha}\leq \frac{1}{2},
\end{equation}
and
\begin{equation}\label{range_gamma_b}
        0<
        \max\Big\{\frac{1}{\alpha}\pr{\frac{d+2}{2d}-\frac{1}{b_d}},\ \frac{d\alpha-2}{2d\alpha}-\frac1d\Big\}
        \leq \frac{1}{\gamma_{b}} \leq \frac{d\alpha-2}{2d\alpha}\leq \frac{1}{2}.
\end{equation}
Consequently, the Sobolev embedding yields
\begin{equation}\label{embedding}
        \norm{u}_{L_{x}^{\gamma_{j},2\alpha}}\lesssim_{\alpha,d}\norm{u}_{H_{x}^{1,\frac{2d\alpha}{d\alpha-2},2\alpha}}, \quad j=a,b.
    \end{equation}
In particular, the implicit constants can be chosen uniformly on the possible values of $a$, $b$.
  
      Recalling $\|V\|_{L^{a,\infty}}+\|\nabla V\|_{L^{b, \infty}}
    \leq M$, we choose $\varepsilon_{sd}>0$ such that
    \begin{equation}
        \varepsilon_{sd}<\pr{\frac{1}{2^{\alpha+1}C^{\alpha+1}M}}^{\frac{1}{\alpha-1}}.
    \end{equation}

    Suppose that $u\in E$. The Strichartz estimates in Proposition \ref{newstrichartz}, Hölder's inequality, and the Sobolev embedding \eqref{embedding} yield
    \begin{align*}
       \norm{\Phi(u)}_{L^{\infty}_{t}L^{2}_{x}}+\norm{\Phi(u)}_{L_{t}^{2\alpha}L_{x}^{\frac{2d\alpha}{d\alpha-2},2\alpha}}&\leq  C\norm{u_{-}}_{L^{2}_{x}}+C\norm{V|u|^{\alpha-1}u}_{L^{2}_{t}L^{\frac{2d}{d+2},2}_{x}}\\
       &\leq C\norm{u_{-}}_{L^{2}}+C\norm{V}_{L^{a,\infty}}\norm{u}^{\alpha-1}_{L^{2\alpha}_{t}L^{\gamma_{a},2\alpha}_{x}}\norm{u}_{L^{2\alpha}_{t}L^{\frac{2d\alpha}{d\alpha-2},2\alpha}_{x}}.
    \end{align*}
        Similarly, we have 
    \begin{align}
        \norm{\nabla \Phi(u)}_{L^{\infty}_{t}L^{2}_{x}}+\norm{\nabla \Phi (u)}_{L^{2\alpha}_{t}L^{\frac{2d\alpha}{d\alpha-2},2\alpha}_{x}}&\leq C \norm{u_{-}}_{H^{1}_x}+C\norm{\nabla(V|u|^{\alpha-1}u)}_{L^{2}_{t} L^{\frac{2d}{d+2},2}_{x}}\\
            &\leq C\norm{u_{-}}_{H^{1}_x}+C\norm{\nabla V}_{L^{b,\infty}}\norm{u}^{\alpha-1}_{L^{2\alpha}_{t}L^{\gamma_{b},2\alpha}_{x}}\norm{u}_{L^{2\alpha}_{t}L^{\gamma_{b},2\alpha}_{x}}\\
            & + C \norm{V}_{L^{a,\infty}}\norm{u}^{\alpha-1}_{L^{2\alpha}_{t}L_{x}^{\gamma_{a},2\alpha}}\norm{\nabla u}_{L^{2\alpha}_{t}L_{x}^{\frac{2d\alpha}{d\alpha-2},2\alpha}}.
    \end{align}
    Therefore, we obtain 
    \begin{align}
        \norm{\Phi(u)}_{L^{\infty}_{t}H^{1}_{x}}&+\norm{\Phi(u)}_{L^{2\alpha}_{t}H^{1,\frac{2d\alpha}{d\alpha-2},2\alpha}_{x}}\\
        &\leq C \norm{u_{-}}_{H^{1}}+(2C)^{\alpha}\varepsilon_{sd}^{\alpha-1}(\norm{V}_{L^{a,\infty}}+\norm{\nabla V}_{L^{b,\infty}})\norm{u}_{L^{2\alpha}_{t}H_{x}^{1,\frac{2d\alpha}{d\alpha-2},2\alpha}}.
    \end{align}
  With our choice of $\varepsilon_{sd}$, these estimates show that $\Phi: E \to E$ is well defined. It remains to show that $\Phi$ is a contraction. For $u,v\in E$, 
    \begin{align*}
        \rho(\Phi(u),\Phi(v))&\leq C\norm{V\pr{|u|^{\alpha-1}u-|v|^{\alpha-1}v}}_{L^{2}_{t}L^{\frac{2d}{d+2},2}_{x}}\\
        &\leq C\norm{V}_{L^{a,\infty}}\rho(u,v)\pr{\norm{u}^{\alpha-1}_{L^{2\alpha}_{t}L^{\gamma_{a},2\alpha}_{x}}+\norm{v}^{\alpha-1}_{L^{2\alpha}_{t}L^{\gamma_{a},2\alpha}_{x}}}\\
        &\leq 2^{\alpha}C^{\alpha+1}\varepsilon_{sd}^{\alpha-1}\norm{V}_{L^{a,\infty}}\rho(u,v)\\
        &\leq \frac{1}{2}\rho(u,v).
    \end{align*}
We then conclude that $\Phi$ has a unique fixed point $u \in E$.
     
     We now show that $u\in C(\mathbb{R}:H^{1}(\mathbb{R}^{d}))$. By the Duhamel formula and Strichartz estimates, for $h>0$, we have  
     \begin{equation}
         \norm{u(t+h)-u(t)}_{H^{1}_x}\leq \norm{(e^{ih\Delta}-I)u(t)}_{H^{1}_x}+C\norm{V|u|^{\alpha-1}u}_{L^{2}_{t}H^{1,\frac{2d}{d+2},2}_{x}((t,t+h)\times \mathbb{R}^{d})}.
     \end{equation}
Moreover, similarly as before, 
\begin{align}
\norm{V|u|^{\alpha-1}u}_{L^{2}_{t}H^{1,\frac{2d}{d+2},2}_{x}((t,t+h)\times \mathbb{R}^{d})}&\lesssim \norm{V}_{L^{a,\infty}}\norm{u}^{\alpha-1}_{L^{2\alpha}_{t}L_{x}^{\gamma_{a},2\alpha}((t,t+h)\times \mathbb{R}^{d})}\norm{u}_{L_{t}^{2\alpha}H^{1,\frac{2d\alpha}{d\alpha-2},2\alpha}_{x}((t,t+h)\times \mathbb{R}^{d})}\\
   		 & + \norm{\nabla V}_{L^{b,\infty}}\norm{u}^{\alpha}_{L^{2\alpha}_{t}L_{x}^{\gamma_{b},2\alpha}((t,t+h)\times \mathbb{R}^{d})}\to 0,
\end{align}
as $h\to 0^{+}$, by \eqref{HI} and the monotone convergence theorem. Therefore, using the strong continuity of the Schrödinger group in $H^{1}$, we obtain 
\begin{equation}
    \lim_{h\to 0^{+}}\norm{u(t+h)-u(t)}_{H^{1}_x}=0.
\end{equation}
The same argument applies for $h<0$.

 Finally, we prove scattering. It suffices to show that  $\{e^{-it\Delta}u(t)\}$ is Cauchy in $H^{1}(\mathbb{R}^{d})$ as $t\to \pm \infty$. Indeed, fix $s<\tau$. Then we have 
   \begin{align}
   		\norm{e^{-i\tau\Delta}u(\tau)-e^{-is\Delta}u(s)}_{H^{1}_{x}}
   		&\lesssim\norm{V|u|^{\alpha-1}u}_{L^{2}_{t} H_{x}^{1,\frac{2d}{d+2},2}((s,\tau)\times \mathbb{R}^{d})}\\
        &\lesssim \norm{V}_{L^{a,\infty}}\norm{u}^{\alpha-1}_{L^{2\alpha}_{t}L_{x}^{\gamma_{a},2\alpha}((s,\tau)\times \mathbb{R}^{d})}\norm{u}_{L_{t}^{2\alpha}H^{1,\frac{2d\alpha}{d\alpha-2},2\alpha}_{x}((s,\tau)\times \mathbb{R}^{d})}\\
   		 & + \norm{\nabla V}_{L^{b,\infty}}\norm{u}^{\alpha}_{L^{2\alpha}_{t}L_{x}^{\gamma_{b},2\alpha}((s,\tau)\times \mathbb{R}^{d})}\\
   		&\qquad\to 0,
   \end{align} 
as $s,\tau\to \pm\infty$, by \eqref{HI} and the monotone convergence theorem.
This implies that the limit of $\{e^{-it\Delta}u(t)\}$ exists in $H^{1}$ as $t\to \pm\infty$. The Duhamel formula  \eqref{Duhamel} shows that the backward limit is $u_{-}$. Denoting the forward limit by $u_{+}$, we have 
	\begin{equation*}
		\norm{u(t)-e^{it\Delta}u_{+}}_{H^{1}_x}=\norm{e^{-it\Delta}u(t)-u_{+}}_{H^{1}_x}\to 0,
	\end{equation*}
as $t\to +\infty$. Thus, $u_+$ can be written as
	\begin{equation}
		u_{+}=\lim_{t\to \infty}e^{-it\Delta}u(t)=u_{-}-i\int_{\mathbb{R}}e^{-is\Delta}V|u|^{\alpha-1}u(s)\,ds.
	\end{equation}
   \end{proof}
   
    \begin{definition}\label{nsm}
        Let $d\geq 3$, $1+4/d\leq \alpha\leq 1+4/(d-2)$, $M>0$ and let $V_{1}$ and $V_{2}$ be $M$-admissible functions in the sense of Definition \ref{Def:admissible}. Let also $$ \mathcal{S}_{V_{j}}: B_M \to H^{1}(\mathbb R^d), \quad j=1,\,2,$$ be the scattering maps associated with {\eqref{eq:NLS}}. The distance between $\mathcal{S}_{V_{1}}$ and $\mathcal{S}_{V_{2}}$ is measured by 
        \begin{equation*}
            \tnorm{\mathcal{S}_{V_{1}}-\mathcal{S}_{V_{2}}}_M:=\sup_{\varphi\in  B_M\setminus\{0\}}\frac{\norm{\mathcal{S}_{V_{1}}(\varphi)-\mathcal{S}_{V_{2}}(\varphi)}_{\dot{H}^{s_{0}}}}{\norm{\varphi}_{\dot{H}^{s_{0}}}^{\alpha}},
        \end{equation*}
        where 
        \begin{equation}
            s_{0}:=\frac{d}{2}-\frac{2}{\alpha-1} \in[0,1]. 
        \end{equation}    
    \end{definition}
\begin{remark}
    We note that $(\mathcal S_{V_1},\mathcal S_{V_2})\mapsto \tnorm{\mathcal S_{V_1}-\mathcal S_{V_2}}_M$ defines an extended metric in the set of scattering maps defined on $B_M$. In particular, we do not claim its finiteness, especially in the case where $V_1-V_2$ is essentially unbounded.
\end{remark}
    
In view of Remark \ref{Remarkborn}, we can  write the scattering map as  
\begin{align}
    \mathcal{S}_{V}(u_{-})&= u_{-}-i\int_{\mathbb{R}}e^{-is\Delta}(V(x)|e^{is\Delta}u_{-}|^{\alpha-1}e^{is\Delta}u_{-})\,ds\\
    &-i\int_{\mathbb{R}}e^{-is\Delta}(V(x)(|u|^{\alpha-1}u(s)-|e^{is\Delta}u_{-}|^{\alpha-1}e^{is\Delta}u_{-}))\,ds. 
\end{align}
Multiplying by $\overline{u_{-}}$ and integrating over $\mathbb{R}^{d}$, we obtain 
\begin{align}\label{Bornapprox}
    i\inner{\mathcal{S}_{V}(u_{-})-u_{-},u_{-}}&=\int_{\mathbb{R}}\int_{\mathbb{R}^{d}}|e^{is\Delta}u_{-}|^{\alpha+1}V(x)\,dx\,ds\\
    &+\int_{\mathbb{R}}\int_{\mathbb{R}^{d}}V(x)(|u|^{\alpha-1}u(s)-|e^{is\Delta}u_{-}|^{\alpha-1}e^{is\Delta}u_{-})\overline{e^{is\Delta}u_{-}}\,dx\,ds. 
\end{align}

 We now consider the localized Gaussian 
 \begin{equation}\label{gaussian}
           \varphi_{\sigma,x_{0}}(x)=e^{-\frac{|x-x_{0}|^{2}}{4\sigma^{2}}}.
       \end{equation}
For $s>-\frac{d}{2}$, we have 
   \begin{equation}
     \norm{\varphi_{\sigma,x_{0}}}_{\dot{H}^{s}}\lesssim_{d,s} \sigma^{\frac{d}{2}-s}.
 \end{equation}     
Thus, for sufficiently small $\sigma>0$, Theorem \ref{TS} applies  to $\varphi_{\sigma,x_{0}}$. This motivates the following lemma.
 
   \begin{lemma}[Approximate identity]\label{identity}
       Let $d\geq 1$, $\alpha>1+\frac{2}{d}$ and $V\in L^{a,\infty}(\mathbb{R}^{d})$ with $1<a\leq \infty$. Then,
       \begin{equation}\label{eq:limapprox}
           \lim_{\sigma\to 0^+}\frac{1}{\sigma^{d+2}}\int\int_{\mathbb{R}\times \mathbb{R}^{d}}|e^{it\Delta}\varphi_{\sigma,x_{0}}(x)|^{\alpha+1}V(x)\,dx\,dt=\lambda_{d,\alpha}\,V(x_0),
       \end{equation}
for almost every $x_{0}\in \mathbb{R}^{d}$, with
       \begin{equation}\label{eq:lambda}
        \lambda_{d,\alpha}:=\pi^{\frac{d+1}{2}}\pr{\frac{4}{\alpha+1}}^{\frac{d}{2}}\frac{\Gamma\pr{\frac{d(\alpha-1)}{4}-\frac{1}{2}}}{\Gamma\pr{\frac{d(\alpha-1)}{4}}}.
    \end{equation}

   \end{lemma}
  \begin{proof}
      Fix $x_{0}\in \mathbb{R}^{d}$ and define
      \begin{equation}
          I^{\sigma}(x_{0})=\frac{1}{\sigma^{d+2}}\int_{\mathbb{R}\times \mathbb{R}^{d}}|e^{it\Delta}\varphi_{\sigma,x_{0}}(x)|^{\alpha+1}V(x)dxdt.
      \end{equation}
           As shown in \cite{ChenMurphy2024}, we have 
      \begin{equation*}
              \displaystyle e^{it\Delta}\varphi_{\sigma,x_{0}}(x):=\pr{\frac{\sigma^{2}}{\sigma^{2}+it}}^{\frac{d}{2}}e^{-\frac{|x-x_{0}|^{2}}{4(\sigma^{2}+it)}}.
      \end{equation*}
      Consequently,
      \begin{equation}
          \abs{e^{it\Delta}\varphi_{\sigma,x_{0}}(x)}^{\alpha+1}=K\pr{\frac{t}{\sigma^2},\frac{x-x_{0}}{\sigma}},
      \end{equation}
      where $K$ is given by
      \begin{equation}\label{eq:K}
          K(t,x):=(1+t^{2})^{-\frac{d(\alpha+1)}{4}}e^{-\frac{|x|^{2}(\alpha+1)}{4(1+t^{2})}}.    
    \end{equation}
    Setting
    \begin{equation}
        \mathcal{K}_1(x):=\int_{\mathbb{R}}K(t,x)\,dt, \quad \mathcal{K}_{\sigma}(x):=\frac{1}{\sigma^{d}}\mathcal{K}_1\pr{\frac{x}{\sigma}},
    \end{equation}
    we note that $\mathcal K_\sigma$ is nonnegative, radial and decreasing. Moreover, for all $\sigma>0$,
    \begin{equation}
        \int_{\mathbb{R}^{d}}\mathcal{K}_{\sigma}(x)\,dx=\lambda_{d,\alpha}.
    \end{equation}
 This implies
\begin{equation}
    |I^{\sigma}(x_{0})-\lambda_{d,\alpha} V(x_{0})|=\abs{\int_{\mathbb{R}^{d}}\mathcal{K}_{\sigma}(x-x_{0})[V(x)-V(x_{0})]\,dx} \leq |I_{1}^{\sigma}(x_{0})|+|I_{2}^{\sigma}(x_{0})|,
\end{equation}
  where 
  \begin{equation}
      I^{\sigma}_{1}(x_{0})=\int_{|x-x_{0}|\leq 1}\mathcal{K}_{\sigma}(x-x_{0})[V(x)-V(x_{0})]\,dx,\,\,\,\,\text{and}\,\,\,\,
      I^{\sigma}_{2}(x_{0})=\int_{|x-x_{0}|>1}\mathcal{K}_{\sigma}(x-x_{0})[V(x)-V(x_{0})]\,dx.
  \end{equation}
Fix $R>0$ and set
\begin{equation}
    V_R:=V\, \chi_{\{|x|\leq R+1\}}.
\end{equation}
 For $|x_{0}|\leq R$, we have $V_R(x)=V(x)$ wherever $|x-x_{0}|\leq 1$. Since $V\in L^{a,\infty}$, Hölder's inequality
gives
\begin{align}
        \norm{V_R}_{L^{1}}\lesssim \norm{V}_{L^{a,\infty}}\norm{\chi_{\{|x|\leq R+1\}}}_{L^{a',1}}<+\infty.
\end{align}
This implies that $V_R \in L^{1}(\mathbb{R}^{d})$. By density, for every $\varepsilon>0$, there exists $V_{R,\varepsilon}\in C^{\infty}_{c}(\mathbb{R}^{d})$ such that 

\begin{equation}
    \norm{V_R-V_{R,\varepsilon}}_{L^{1}}<\varepsilon.
\end{equation}
For $|x_{0}|\leq R$, we further decompose
\begin{equation}
    I_{1}^{\sigma}(x_{0})= I_{1,1}^{\sigma}(x_{0})+I_{1,2}^{\sigma}(x_{0}),
\end{equation}
where 
\begin{align}
    &I_{1,1}^{\sigma}(x_{0}):=\int_{|x-x_{0}|
    \leq 1}\mathcal{K}_{\sigma}(x-x_{0})[(V_R-V_{R,\varepsilon})(x)-(V_R-V_{R,\varepsilon})(x_{0})]\,dx,\\
    &I_{1,2}^{\sigma}(x_{0}):=\int_{|x-x_{0}|\leq 1}\mathcal{K}_{\sigma}(x-x_{0})(V_{R,\varepsilon}(x)-V_{R,\varepsilon}(x_{0}))\,dx.
\end{align}
The first term satisfies the following: 
\begin{align}
        |I^{\sigma}_{1,1}(x_{0})|&\lesssim \sup_{\sigma>0} \int_{\mathbb{R}^{d}}\mathcal{K}_{\sigma}(x-x_{0})|(V_R-V_{R,\varepsilon})(x)|\,dx+|(V_R-V_{R,\varepsilon})(x_{0})|\\
        &\lesssim \mathcal{M}(V_R-V_{R,\varepsilon})(x_{0})+|(V_R-V_{R,\varepsilon})(x_{0})|,
\end{align}
where $\mathcal{M}$ denotes the Hardy–Littlewood maximal function. Furthermore, 
\begin{equation}
    |I^{\sigma}_{1,2}(x_{0})|\lesssim \int_{\mathbb
    {R}^{d}}\mathcal{K}_{1}(z)|V_{R,\varepsilon}(x_{0}+\sigma z)-V_{R,\varepsilon}(x_{0})|\,dz.
\end{equation}
Since $V_{R,\varepsilon}\in C^{\infty}_{c}(\mathbb{R}^{d})$, we have that
\begin{equation}
    \lim_{\sigma\to 0^+} \mathcal{K}_{1}(z)|V_{R,\varepsilon}(x_{0}+\sigma z)-V_{R,\varepsilon}(x_{0})|=0.
\end{equation}
Moreover,
\begin{equation}
    \mathcal{K}_{1}(\cdot)|V_{R,\varepsilon}(x_{0}+\sigma \cdot)-V_{R,\varepsilon}(x_{0})|\leq 2\norm{V_{R,\varepsilon}}_{L^{\infty}}\mathcal{K}_{1}(\cdot)\in L^{1}(\mathbb{R}^{d}).
\end{equation}
    Thus, the dominated convergence theorem implies $|I_{1,2}^{\sigma}(x_{0})| \to 0$ as $\sigma \to 0^+$. Therefore, 
\begin{equation*}
    \limsup_{\sigma\to 0^{+}}{|I_{1}^{\sigma}(x_{0})|}\lesssim \mathcal{M}(V_R-V_{R,\varepsilon})(x_{0})+|(V_R-V_{R,\varepsilon})(x_{0})|.
\end{equation*}
Now, let $\eta>0$ and
\begin{equation}
    A_{R,\eta}:=\braces{|x_{0}|\leq R : \limsup_{\sigma\to 0^{+}}|{I_{1}^{\sigma}}(x_{0})|>\eta}.
\end{equation}
The Hardy-Littlewood maximal inequality and the Chebyshev inequality guarantee
\begin{align}
    \mu\pr{A_{R,\eta}}
    & \leq \mu\pr{\braces{x_{0}: |\mathcal{M}(V_R-V_{R,\varepsilon})(x_{0})|>\frac{\eta}{2}}}+\mu\pr{\braces{x_{0}: |(V_R-V_{R,\varepsilon})(x_{0})|>\frac{\eta}{2}}}\\
    &\lesssim \frac{1}{\eta}\norm{V_R-V_{R,\varepsilon}}_{L^{1}}\lesssim \frac{\varepsilon}{\eta}.
\end{align}
Since $\varepsilon>0$ is arbitrary, we conclude that $\mu(A_{R,\eta})=0$ for all $\eta>0$. Therefore, for all $\eta>0$,
\begin{equation}
    \mu\left( \left\{x_0 : \limsup_{\sigma\to 0^{+}}|{I_{1}^{\sigma}}(x_{0})|>\eta\right\}\right) = \mu\left( \bigcup_{R\in \mathbb{N}}A_{R,\eta}\right) = 0.
\end{equation}
Hence, $I_{1}^{\sigma}(x_{0})$ converges to zero as $\sigma\to 0^+$ for almost every $x_{0}\in \mathbb{R}^{d}$.
Next, following the argument in \cite[proof of Proposition~2.2]{ChenMurphy2024}, we obtain, for any $0<s<\frac{d(\alpha-1)}{2}-1$,
\begin{align}\label{chebyshev}
    \int_{|x|>1}\mathcal{K}_{\sigma}(x)\,dx& =\int_{|y|>\frac{1}{\sigma}}\mathcal{K}_1(y)\,dy\\
    &\leq \sigma^{s}\int_{\mathbb{R}^{d}}|y|^{s}\mathcal{K}_1(y)\,dy\\
        &=\pr{\frac{4}{\alpha+1}}^{\frac{d+s}{2}}\sigma^{s}\pr{\int_{\mathbb{R}}(1+t^{2})^{-\frac{d(\alpha-1)}{4}+\frac{s}{2}}\,dt}\pr{\int_{\mathbb{R}^{d}}|z|^{s}e^{-|z|^{2}}\,dz}\\
    &=C_{d,\alpha,s}\sigma^{s}\int_{\mathbb{R}}(1+t^{2})^{-\frac{d(\alpha-1)}{4}+\frac{s}{2}}\,dt\\
    &\lesssim_{s,d,\alpha}\sigma^{s},
\end{align}
where 
\begin{equation}
C_{d,\alpha,s}=\pr{\frac{4}{\alpha+1}}^{\frac{d+s}{2}}\frac{\pi^{\frac{d}{2}}}{\Gamma\pr{\frac{d}{2}}}\Gamma\pr{\frac{s+d}{2}}.
\end{equation}
Note that
   
\begin{align}
    |I^{\sigma}_{2}(x_{0})|&=\abs{\int_{|y|>1}\mathcal{K}_{\sigma}(y)[V(x_{0}+y)-V(x_{0})]\,dy}\\
    &\leq |I_{2,1}^{\sigma}(x_{0})|+|I_{2,2}^{\sigma}(x_{0})|,
\end{align}
where
\begin{equation}
    I^{\sigma}_{2,1}(x_{0}):=\int_{|y|>1}\mathcal{K}_{\sigma}(y)V(x_{0}+y)\,dy, \quad\text{and}\quad I^{\sigma}_{2,2}(x_{0}):=\int_{|y|>1}\mathcal{K}_{\sigma}(y)V(x_{0})\,dy.
\end{equation}
Using \eqref{chebyshev}, we obtain 
\begin{equation}
    |I^{\sigma}_{2,2}(x_{0})|\lesssim \sigma^{s}|V(x_{0})|\to 0, 
\end{equation}
as $\sigma\to 0^+$. 

For $1<a\leq \infty$, H\"older's inequality and interpolation give

\begin{align}
        |I^{\sigma}_{2,1}(x_{0})|&\lesssim \norm{\mathcal{K}_{\sigma}\,\chi_{\{|y|>1\}}}_{L^{a',1}_{y}}\norm{V(x_{0}+\cdot)}_{L^{a
        ,\infty}}\\
            &\lesssim \norm{\mathcal{K}_{\sigma}\, \chi_{\{|y|>1\}}}^{1-\frac{1}{a}}_{L^{1}}\norm{\mathcal{K}_{\sigma}\, \chi_{\{|y|>1\}}}_{L^{\infty}}^{\frac{1}{a}}\norm{V}_{L^{a,\infty}}. \label{inter}
\end{align}
By \eqref{chebyshev}, the $L^{1}$ norm in the right-hand side is bounded by $C\sigma^{s}$. Moreover, using the explicit form \eqref{eq:K}, we estimate the $L^{\infty}$ norm as follows:
\begin{equation}\label{eq:outball}
    \norm{\mathcal{K}_{\sigma}\, \chi_{\{|y|>1\}}}_{L^{\infty}}\leq \int_{\mathbb{R}}(1+\tau^{2})^{-\frac{d(\alpha+1)}{4}}\sigma^{-d}e^{-\frac{(\alpha+1)}{4\sigma^{2}(1+\tau^{2})}}d\tau.
\end{equation}
Let 
\begin{equation}\label{eq,f-sigma}
    f_{\sigma}(\tau)=(1+\tau^{2})^{-\frac{d(\alpha+1)}{4}}\sigma^{-d}e^{-\frac{(\alpha+1)}{4\sigma^{2}(1+\tau^{2})}}.
\end{equation}
Its maximum is attained at 
\begin{equation}
    \sigma_{c}=\pr{\frac{\alpha+1}{2d(1+\tau^{2})}}^{\frac{1}{2}}.
\end{equation}
Consequently, 
\begin{equation}\label{bound:f-sigma}
    |f_{\sigma}(\tau)|\lesssim (1+\tau^{2})^{-\frac{d(\alpha-1)}{4}}.
\end{equation}
Therefore, the right-hand side of \eqref{bound:f-sigma} belongs to $L^{1}(\mathbb{R})$ whenever $\alpha>1+\frac{2}{d}$. Moreover, the exponential factor in \eqref{eq,f-sigma} guarantees, for every $\tau\in \mathbb R$,
\begin{equation}
    \lim_{\sigma\to 0^+}f_{\sigma}(\tau)=0.
\end{equation}
    Hence, the dominated convergence theorem implies that the right-hand side of \eqref{eq:outball} approaches $0$ as $\sigma\to 0^{+}$. This finishes the proof.

  \end{proof}

\begin{proof}[Proof of Theorem \ref{uniqueness}]
 Fix $\sigma>0$ sufficiently small, with  $\varphi_{\sigma,x_{0}}$ defined in \eqref{gaussian}. For $j=1,2$, let $a_{j}$ be an exponent corresponding to $V_{j}$ in Definition~\ref{Def:admissible}, and let $u_{j}$ solve \eqref{eq:NLS} with nonlinearity $V_{j}|u_{j}|^{\alpha-1}u_{j}$ and scatter to $\varphi_{\sigma,x_{0}}$ as $t\to -\infty$. Then,

\begin{align*}
            \mathcal{S}_{V_{j}}(\varphi_{\sigma,x_{0}})=&\,\varphi_{\sigma,x_{0}}-i \int_{\mathbb{R}} e^{-it\Delta}V_{j}(x)|u_{j}|^{\alpha-1}u_{j}(t)\,dt\\
        =&\,\varphi_{\sigma,x_{0}}-i\int_{\mathbb{R}}e^{-it\Delta}(V_{j}(x)|e^{it\Delta}\varphi_{\sigma,x_{0}}|^{\alpha-1}e^{it\Delta}\varphi_{\sigma,{x_{0}}})\,dt\\
        &-i\int_{\mathbb{R}}e^{-it\Delta}[V_{j}(x)(|u_{j}|^{\alpha-1}u_{j}-|e^{it\Delta}\varphi_{\sigma,x_{0}}|^{\alpha-1}e^{it\Delta}\varphi_{\sigma,x_{0}})]\,dt.
\end{align*}
Since $\mathcal{S}_{V_{1}}=\mathcal{S}_{V_{2}}$ on $B_M$, \eqref{Bornapprox} yields

\begin{align}\label{4estimates}
   \int_{\mathbb{R}\times \mathbb{R}^{d}}|e^{it\Delta}&\varphi_{\sigma,x_{0}}|^{\alpha+1}[V_{1}-V_{2}](x)\,dx\,dt \\
    & =\sum_{j=1}^{2}(-1)^{j}\int_{\mathbb{R}\times \mathbb{R}^{d}}V_{j}(x)[|u_{j}|^{\alpha-1}u_{j}-|e^{it\Delta}\varphi_{\sigma,x_{0}}|^{\alpha-1}e^{it\Delta}\varphi_{\sigma,x_{0}}]\,\overline{e^{it\Delta}\varphi_{\sigma,x_{0}}}\,dx\,dt.
\end{align}
To estimate each term on the right-hand side of \eqref{4estimates}, we use $\gamma_{a_{j}}$ defined in \eqref{gammas}. For $j=1,2$, Hölder's inequality yields
\begin{align}\label{est1}
		\norm{V_{j}[|u_{j}|^{\alpha-1}u_{j}-|e^{it\Delta}\varphi_{\sigma,x_{0}}|^{\alpha-1}e^{it\Delta}\varphi_{\sigma,x_{0}}]\,\overline{e^{it\Delta}\varphi_{\sigma,x_{0}}}}_{L^{1}_{t}L^{1}_{x}}&\lesssim \norm{V_{j}}_{L^{a_{j},\infty}}\norm{e^{it\Delta}\varphi_{\sigma,x_{0}}}_{L_{t}^{2}L^{\frac{2d}{d-2},2}_{x}}\\
        &\times \pr{\norm{u_{j}}^{\alpha-1}_{L^{2\alpha}_{t}L_{x}^{\gamma_{a_{j}},2\alpha}}+\norm{e^{it\Delta}\varphi_{\sigma,x_{0}}}_{L^{2\alpha}_{t}L_{x}^{\gamma_{a_{j}},2\alpha}}^{\alpha-1}}\\
        &\times \norm{u_{j}-e^{it\Delta}\varphi_{\sigma,x_{0}}
        }_{L^{2\alpha}_{t}L_{x}^{\frac{2d\alpha}{d\alpha-2},2\alpha}}.
\end{align}
Set 
\begin{equation}
    s_{a_{j}}:=\frac{d}{2}-\frac{2-d/a_{j}}{\alpha-1} \in [0,1].
\end{equation}
The Sobolev embedding, interpolation, and Strichartz estimates imply
\begin{align}
\norm{u_{j}}_{L^{2\alpha}_{t}L_{x}^{\gamma_{a_{j}},2\alpha}}&\lesssim \norm{u_{j}}_{L^{2\alpha}_{t}H^{s_{a_{j}},\frac{2d\alpha}{d\alpha-2},2\alpha}_{x}}\\
    &\lesssim \norm{\varphi_{\sigma,x_{0}}}^{1-s_{a_{j}}}_{L^{2}}\norm{ \varphi_{\sigma,x_{0}}}_{H^{1}}^{s_{a_{j}}}\lesssim \sigma ^{\frac{d}{2}-s_{a_{j}}},
\end{align}
 and 
 \begin{equation}
     \norm{e^{it\Delta}\varphi_{\sigma,x_{0}}}_{L^{2\alpha}_{t}L^{\gamma_{a_{j}}
         ,2\alpha}_{x}}\lesssim \norm{\varphi_{\sigma,x_{0}}}_{H^{s_{a_{j}}}}\lesssim \sigma^{\frac{d}{2}-s_{a_{j}}}.
     \end{equation}
 The Duhamel Formula implies
 \begin{align}
     \norm{u_{j}(t)-e^{it\Delta}\varphi_{\sigma,x_{0}}}_{L^{2\alpha}_{t}L^{\frac{2d\alpha}{d\alpha-2},2\alpha}_{x}}&\lesssim\norm{V_{j}}_{L^{a_{j},\infty}}\norm{u_{j}}^{\alpha-1}_{L^{2\alpha}_{t}H^{s_{a_{j}},\frac{2d\alpha}{d\alpha-2},2\alpha}_{x}}\norm{u_{j}}_{L^{2\alpha}_{t}L^{\frac{2d\alpha}{d\alpha-2},2\alpha}_{x}}\\
         &\lesssim \sigma^{\frac{d}{2}+(\alpha-1)\pr{\frac{d}{2}-s_{a_{j}}}}.
 \end{align}
 Finally, 
 \begin{equation}
   \norm{e^{it\Delta}\varphi_{\sigma,x_{0}}}_{L^{2}_{t}L_{x}^{\frac{2d}{d-2},2}}\lesssim \norm{\varphi_{\sigma,x_{0}}}_{L^{2}}\lesssim \sigma^{\frac{d}{2}}.
 \end{equation}
Combining these estimates, we get
 \begin{align}\label{rate}
     \mathrm{RHS}\eqref{est1}&\lesssim \norm{V_{j}}^{2}_{L^{a_{j},\infty}}\norm{\varphi_{\sigma,x_{0}}}_{L^{2
     }}\pr{\norm{u_{j}}^{\alpha-1}_{L^{2\alpha}_{t}H_{x}^{s_{a_{j}},\frac{2d\alpha}{d\alpha-2},2\alpha}}+\norm{e^{it\Delta}\varphi_{\sigma,x_{0}}}_{L^{2\alpha}_{t}H_{x}^{s_{a_{j}},\frac{2d\alpha}{d\alpha-2},2\alpha}}^{\alpha-1}}\\
     &\quad \times \norm{u_{j}}^{\alpha-1}_{L^{2\alpha}_{t}H_{x}^{s_{a_{j}},\frac{2d\alpha}{d\alpha-2},2\alpha}}\norm{u_{j}}_{L_{t}^{2\alpha}L_{x}^{\frac{2d\alpha}{d\alpha-2},2\alpha}}\\
      &\lesssim \sigma^{d+\pr{d-2s_{a_{j}}}(\alpha-1)}\norm{V_{j}}^{2}_{L^{a_{j},\infty}}\\
        &=\sigma^{d+4-\frac{2d}{a_{j}}}\norm{V_{j}}_{L^{a_{j},\infty}}^{2}.
 \end{align}
It follows that
\begin{equation}
    \abs{\frac{1}{\sigma^{d+2}}\int_{\mathbb{R}\times \mathbb{R}^{d}}|e^{it\Delta}\varphi_{\sigma,x_{0}}|^{\alpha+1}V_{1}(x)\,dxdt-\frac{1}{\sigma^{d+2}}\int_{\mathbb{R}\times \mathbb{R}^{d}}|e^{it\Delta}\varphi_{\sigma,x_{0}}|^{\alpha+1}V_{2}(x)\,dxdt}\lesssim \sum_{j=1}^{2}\norm{V_{j}}_{L^{a_{j},\infty}}^{2}\sigma^{2-\frac{2d}{a_{j}}}.
\end{equation}
By letting $\sigma\to 0^+$, Lemma \ref{identity} gives 
\begin{equation}\label{eq:equality_V1_V2}
    \lambda_{d,\alpha}V_{1}(x_0)-\lambda_{d,\alpha}V_{2}(x_{0})=0,
\end{equation}
for almost every $x_{0}\in \mathbb{R}^{d}$. Hence $V_{1}=V_{2}$ a.e., as claimed.

\end{proof}

\begin{proof}[Proof of Theorem \ref{stability}]
    Recall that $s_0$ is defined as
    \begin{equation*}
        s_{0}=\frac{d}{2}-\frac{2}{\alpha-1}.
    \end{equation*}
It follows from \eqref{Bornapprox} that

\begin{align}\label{last-est}
    \int_{\mathbb{R}\times \mathbb{R}^{d}}|e^{it\Delta}&\varphi_{\sigma,x_{0}}|^{\alpha+1}[V_{1}-V_{2}](x)dxdt\\
        =&\quad i\inner{\mathcal{S}_{V_{1}}(\varphi_{\sigma,x_{0}})-\mathcal{S}_{V_{2}}(\varphi_{\sigma,x_{0}}),\varphi_{\sigma,x_{0}}}\\
    & -\int_{\mathbb{R}\times \mathbb{R}^{d}}V_{1}(x)[|u_{1}|^{\alpha-1}u_{1}-|e^{it\Delta}\varphi_{\sigma,x_{0}}|^{\alpha-1}e^{it\Delta}\varphi_{\sigma,x_{0}}]\,\overline{e^{it\Delta}\varphi_{\sigma,x_{0}}}\,dx\,dt\\
    & +\int_{\mathbb{R}\times \mathbb{R}^{d}}V_{2}(x)[|u_{2}|^{\alpha-1}u_{2}-|e^{it\Delta}\varphi_{\sigma,x_{0}}|^{\alpha-1}e^{it\Delta}\varphi_{\sigma,x_{0}}]\,\overline{e^{it\Delta}\varphi_{\sigma,x_{0}}}\,dx\,dt.
\end{align}

The Cauchy-Schwarz inequality and Definition \ref{nsm} yield

\begin{align}
    |
\inner{
(\mathcal{S}_{V_1}-\mathcal{S}_{V_2})
(\varphi_{\sigma,x_0}),
\varphi_{\sigma,x_0}
}|&\leq \tnorm{\mathcal{S}_{V_{1}}-\mathcal{S}_{V_{2}}}_M\norm{\varphi_{\sigma,x_{0}}}^{\alpha}_{\dot{H}^{s_{0}}}\norm{\varphi_{\sigma,x_{0}}}_{\dot{H}^{-s_{0}}}\\
&\lesssim  \tnorm{\mathcal{S}_{V_{1}}-\mathcal{S}_{V_{2}}}_M\,\sigma^{\frac{d}{2}+\alpha\pr{\frac{d}{2}-s_{0}}+s_{0}}\\
&= \tnorm{\mathcal{S}_{V_{1}}-\mathcal{S}_{V_{2}}}_M \,\sigma^{d+2}.
\end{align}
Combining this with \eqref{rate}, we obtain

    \begin{align}
        \frac{1}{\sigma^{d+2}}\abs{\int_{\mathbb{R}\times \mathbb{R}^{d}}|e^{it\Delta}\varphi_{\sigma,x_{0}}|^{\alpha+1}[V_{1}-V_{2}](x)dxdt}\lesssim \tnorm{\mathcal{S}_{V_{1}}-\mathcal{S}_{V_{2}}}_M+\sum_{j=1}^{2}\norm{V_{j}}_{L^{a_{j},\infty}}^{2}\sigma^{2-\frac{2d}{a_{j}}}.
    \end{align}
Therefore, by using Lemma \ref{identity} analogously to \eqref{eq:equality_V1_V2}, we have
    \begin{align}
        \lambda_{d,\alpha}|(V_{1}-V_{2})(x_{0})|&=\lim_{\sigma\to 0^+}\abs{\frac{1}{\sigma^{d+2}}\int_{\mathbb{R}\times \mathbb{R}^{d}}|e^{it\Delta}\varphi_{\sigma,x_{0}}|^{\alpha+1}[V_{1}-V_{2}](x)dxdt}\\
        &\lesssim \tnorm{\mathcal{S}_{V_{1}}-\mathcal{S}_{V_{2}}}_M,
    \end{align}
for almost every $x_{0}\in \mathbb{R}^{d}$.

\end{proof}

  \subsection*{Acknowledgments}
L.C. was partially supported by Conselho Nacional de Desenvolvimento Cient\'ifico e Tecnol\'ogico - CNPq grants 307733/2023-8 and 404800/2024-6, Funda\c{c}\~ao de Amparo à Pesquisa do Estado de Minas Gerais - FAPEMIG grants APQ-03186-24 and APQ-03752-25, and CAPES/COFE\-CUB grant 88887.879175/2023-00. 
Jayden B. Gonzalez thanks the Fundação de Amparo à Pesquisa do Estado de Minas Gerais (FAPEMIG) for its financial support. This study was financed in part by the Coordenação de Aperfeiçoamento de Pessoal de Nível Superior - Brasil (CAPES) – Finance Code  001.

\bibliographystyle{abbrv}


\end{document}